\documentclass[12pt]{amsart}
\usepackage{amsmath,amsthm,amsfonts,amssymb,times,latexsym,mathabx,url}

\newtheorem{theorem}{Theorem}[section]

\newtheorem{lem}[theorem]{Lemma}

\numberwithin{equation}{section}

\renewcommand{\d}{\delta}
\newcommand{\e}{\varepsilon}

\newcommand{\A}{\mathcal{A}}

\newcommand{\C}{\mathbb{C}}

\newcommand{\N}{\mathbb{N}}

\newcommand{\R}{{\mathbb R}}

\newcommand{\T}{{\mathbb T}}
\newcommand{\cT}{{\mathcal T}}

\newcommand{\Z}{\mathbb{Z}}

\renewcommand{\phi}{\varphi}

\makeatletter
\renewcommand{\pmod}[1]{\allowbreak\mkern7mu({\operator@font mod}\,\,#1)}
\makeatother

\renewcommand{\leq}{\leqslant}
\renewcommand{\geq}{\geqslant}

\newcommand{\tr}{\operatorname{tr}}

\begin{document}

\title{Uniformly vanishing trigonometric polynomials with \\positive integer coefficients}

\author{ Mikhail R. Gabdullin,  Yury Skvortsov}

\address{Centre de Recerca Matemàtica\\
	Campus de Bellaterra, Edifici C
	08193 Bellaterra (Barcelona), Spain} 
\email{mikhail.gabdullin@gmail.com}

\address{Lomonosov Moscow State University, Moscow, Russia}
\email{iura.skvortsov2@gmail.com}

\begin{abstract}
We prove that there exists a sequence of trigonometric polynomials with positive integer coefficients that converges uniformly to zero on every interval of the form $[\e, 2\pi-\e]$, with $\e>0$.  We also provide two applications in real Banach spaces. First, we show that there is a sequence $u\in l_1$ such that sums of its shifts are dense in $l_p$ for every $p>1$ and also in $c_0$. Second, we establish existence of a function $f\in L_1(\R)$ such that sums of its shifts are dense in $L_p(\R)$ for each $p>1$. This answers questions of Borodin and Konyagin from 2018. 
\end{abstract}

\date{\today}
\maketitle	

\section{Introduction}

Let $\T=\R/2\pi\Z$ be the one-dimensional torus. For a subset $A\subseteq \C$, we define $\cT(A)$ to be the set of trigonometric polynomials with coefficients from the set $A$, that is,
$$
\cT(A)=\bigg\{\sum_{k\in H}a_ke^{ikx}: a_k\in A\setminus\{0\}, \, H\subset\Z, \, 0<|H|<\infty\bigg\}.
$$
It is well-known that $\cT(\C)$ is dense in the spaces $C(\T)$ and $L_p(\T)$. Approximation by trigonometric polynomials with integer or natural coefficients, that is, by elements of $\cT(\Z)$ and $\cT(\N)$, has also been studied extensively. %; see \cite{}.

In this paper we are interested in the possibility of approximating zero by
such polynomials. More precisely, two earlier results are particularly
relevant. A consequence of a theorem of Fekete \cite{F} is that there
exists a sequence of polynomials in $\cT(\Z)$ which converges
uniformly to zero on every interval $[\e,2\pi-\e]$,\, $0<\varepsilon<\pi$. Note that, by Parseval's identity, such uniform convergence is impossible on the whole
circle.  On the other hand, Borodin and Konyagin \cite{BK}
constructed a sequence of polynomials in $\mathcal T(\mathbb N)$ which
converges to zero almost everywhere on
$\T$. Our main result simultaneously generalizes these two statements.

\begin{theorem}\label{th1.1} 
There exists a sequence of trigonometric polynomials with positive integer coefficients that converges uniformly to zero on every interval of the form $[\e, 2\pi-\e]$, with $\e>0$.
\end{theorem}

\bigskip 

The question of the existence of such polynomials was posed in \cite{BK} in connection with the density of semigroups in Banach spaces (see also \cite{BS} for a detailed discussion of this topic). In particular, Theorem \ref{th1.1} allows us to establish the following results. We let $l_p$ denote the real space $l_p(\Z)$, $p\geq1$, and take $L_p(\R)$ to consist of real-valued functions. For a sequence $u\colon\Z\to\C$, we denote by $Tu$ its right shift (that is, the sequence defined by $(Tu)_n=u_{n-1}$ for all $n\in\Z$).

\begin{theorem}\label{th1.2}
There is a sequence $u\in l_1$ such that sums of its shifts 
$$
\sum_{i=1}^kT^{a_i}u, \quad k\in\N, a_i\in\Z,
$$
are dense in $l_p$ for every $p>1$ and also in the real space $c_0$. 	
\end{theorem}

The next is a continuous analog of Theorem \ref{th1.2}.

\begin{theorem}\label{th1.3}
There exists a function $f\in L_1(\R)$ such that sums of its shifts
\begin{equation}\label{1.1}
\sum_{i=1}^kf(x-a_i), \quad k\in\N, \, a_i\in\R,	
\end{equation}
are dense in the real space $L_p(\R)$ for each $p>1$.
\end{theorem}

The density assertions in Theorems \ref{th1.2} and \ref{th1.3} were established for $2\leq p<\infty$ in \cite{B} and \cite{BK}, respectively (with $u\in l_2$ and $f\in L_2(\R)$). We expect that Theorem~\ref{th1.1} will have further applications in this area.

\bigskip

\textbf{Declaration of AI usage.} AI tools were used in the development of mathematical arguments and proofs. All AI-generated contributions were carefully verified and revised by the authors, who take full responsibility for the final results.

%\bigskip 

%\textbf{Acknowledgements.} 

%\bigskip

%\textbf{Notation.} We write $f\ll g$ when $|f|/g$,  Lebesgue measure $|E|$, 

%Also $e(x)=e^{ix}$ and $\|x\|=\min_{j\in\Z}|x-2\pi j|$

%\newpage 

\section{Proof of Theorem \ref{th1.1}}

Fix $0<\e<\pi$, put $K=\{e^{ix}:\e\leq x\leq2\pi-\e\}$ and write $\|P\|_K=\max_{z\in K}|P(z)|$. It suffices to find a polynomial $P$ with positive integer coefficients and $\|P\|_K<\e$ for each such $\e$, and then take $\e=1/j$.

Let $T_n$ be the Chebyshev polynomial of the first kind. For a parameter $c>1$ and $n\geq1$, put
\begin{equation*}
R_n(c;w)=T_n\!\left(\frac{c}{2}(w+w^{-1})\right).
\end{equation*}
Rivin \cite[Theorem~3]{Rivin} proved that for every $c>1$ the powers of $w$ occurring in $R_n(c;w)$ are $w^{-n},w^{-n+2},\ldots,w^{n-2},w^n$, all with positive coefficients. We give a direct proof because the published argument contains minor inaccuracies.

With $c$ fixed, set $L_0=1$ and, for $n\geq1$, let
\begin{equation*}
M(z)=\begin{pmatrix}1 & 1-c^{-2}\\ z & z\end{pmatrix},\qquad L_n(z)=\tr(M(z)^n).
\end{equation*}
In the trace expansion, a product $M_{i_1i_2}\cdots M_{i_ni_1}$ is a positive multiple of $z^k$ if exactly $k$ of the indices $i_1,\ldots,i_n$ equal $2$. Every $k$ from $0$ to $n$ occurs, and the only term of degree $n$ is $M_{22}^n=z^n$. Thus $L_n$ is monic with positive coefficients in every degree from $0$ to $n$.

For $w\neq0$, the matrix $A=(c/w)M(w^2)$ has determinant $1$ and trace $s=c(w+w^{-1})$. Put $u_n=\tr(A^n)$. Multiplying the Cayley--Hamilton identity $A^2-sA+I=0$ by $A^{n-1}$ and taking traces, we obtain
\begin{equation*}
u_{n+1}=s u_n-u_{n-1}\quad(n\geq1),\qquad u_0=\tr I=2,\quad u_1=s.
\end{equation*}
Since $T_0(x)=1$, $T_1(x)=x$ and $T_{n+1}(x)=2xT_n(x)-T_{n-1}(x)$, the sequence $2T_n(s/2)$ satisfies the same recurrence with the same initial values. Rivin's assertion now follows from
\begin{equation*}
2R_n(c;w)=2T_n(s/2)=\tr(A^n)=(c/w)^n L_n(w^2).
\end{equation*}

For the given arc $K$, take $c=1/\cos(\e/2)$ for all $n$. For $\e\leq x\leq2\pi-\e$ we have $|c\cos(x/2)|\leq1$, so taking $w=e^{ix/2}$ gives
\begin{equation}\label{2.1}
|L_n(e^{ix})|=2c^{-n}|T_n(c\cos(x/2))|\leq 2c^{-n}.
\end{equation}
Since the polynomials $L_k$ are monic and $\deg L_k=k$, for each $n$ there are  numbers $\delta_{n,k}\in(0,1]$ for $k=n-1,\ldots,0$ such that 
\begin{equation*}
P_n=L_n+\sum_{k=0}^{n-1}\delta_{n,k}L_k.
\end{equation*}
has positive integer coefficients in degrees $0,\ldots,n$. By a diagonal argument, one can choose a subsequence $\A$ along which $\delta_{n,k}$ converges for each fixed $k$. By (\ref{2.1}), $\sum_{k\geq0}\|L_k\|_K<\infty$, so that the corresponding $P_n$ converge uniformly on $K$. The Laurent polynomials $D_n(z)=P_n(z)P_n(z^{-1})$ also converge uniformly along $\A$, since $D_n=|P_n|^2$ on $K$.

For $|j|\leq n$, the coefficient of $z^j$ in $D_n$ is a sum of $n+1-|j|$ positive integers. Thus for each fixed $j$ this coefficient tends to infinity. Fix $m\in\A$ so that $\|D_n-D_m\|_K<\e$ for every $n\in\A$ with $n>m$. Now we can take $n\in\A$ so large that each coefficient of $D_n$ exceeds the corresponding coefficient of $D_m$. Then $P(z)=z^n(D_n(z)-D_m(z))$ has positive integer coefficients and $\|P\|_K<\e$. This concludes the proof.

\section{Proof of Theorems \ref{th1.2} and \ref{th1.3}}

\subsection{Proof of Theorem \ref{th1.2}} We will need the subspace 
\begin{equation*}
l_1^0=\Big\{u\in l_1: \sum_{n\in\Z}u_n=0\Big\}	
\end{equation*}
of $l_1$. Also, for a sequence $u\colon\Z\to\R$, let
$$
R(u)=\Big\{\sum_{i=1}^kT^{a_i}u: k\in\N, a_i\in\Z\Big\} 
$$
be the set of sums of its shifts. The following statement is the cornerstone of our argument.

\begin{lem}\label{lem4.1}
The set of $u\in l_1^0$ for which $-u/2\in \overline{R(u)}^{l_p}$ for each $p>1$ is dense in $l_1^0$.	
\end{lem}

We first deduce Theorem \ref{th1.2} from this lemma. For $n\geq1$, set $p_n=1+1/n$. Let $U_n$ be the set of $u\in l_1^0$ for which there is a Laurent polynomial $A$ with positive integer coefficients such that
\begin{equation}\label{4.1}
\|A(T)u+u/2\|_{p_n}<1/n.	
\end{equation}
Write $e_j$ for the sequence equal to $1$ at $j$ and $0$ elsewhere. Let $V_n$ be the set of $u\in l_1^0$ for which there is a Laurent polynomial $B$ with real coefficients such that
\begin{equation}\label{4.2}
\|B(T)u-e_0\|_{p_n}<1/n.	
\end{equation}
For each $n$, the sets $U_n$ and $V_n$ are open in $l_1^0$, since for fixed $A,B$ the left sides of (\ref{4.1}), (\ref{4.2}) are continuous in $u$ in $l_1$-norm. 

Lemma \ref{lem4.1} tells us that each $U_n$ is dense in $l_1^0$. We claim that this holds for each $V_n$ too. In fact, the set of shifts of any nonzero finitely supported sequence $w$ has dense linear span in $l_{p_n}$.  Indeed, fix $w$ and assume that $y\in l_{p_n'}(\Z)$ (here $p_n'=p_n/(p_n-1)$) is such that $(T^aw,y)=0$ for each $a\in\Z$. Consider the Laurent polynomial $Q(z)=\sum_kw_kz^k$. Then $w=Q(T)e_0$ and, for every $a$, 
$$
0=(y,T^aQ(T)e_0)=(Q(T^{-1})y,T^ae_0)=(Q(T^{-1})y,e_a),
$$
so that $Q(T^{-1})y=0$. Write $Q(z)=Az^r(z-z_1)\cdots(z-z_l)$, where $r\in\Z$. Then 
$$
Q(T^{-1})y=AT^{-r}(T^{-1}-z_1I)\cdots(T^{-1}-z_lI)y=0.
$$
Since the shift $T^{-1}$ does not have eigenvectors in $l_{p_n'}$, it follows that $y=0$. Thus, $V_n$ contains every nonzero finitely supported sequence from $l_1^0$ and thus is dense in $l_1^0$.

By the Baire category theorem, there is $q\in l_1^0$ which belongs to all $U_n$ and all $V_n$. For each $n$, we take the corresponding polynomials $A_n,B_n$. Fix $p>1$. For $n$ large enough, $p_n\leq p$ and thus
$$
\|A_n(T)q+q/2\|_p\leq \|A_n(T)q+q/2\|_{p_n}<1/n	
$$
and 
$$
\|B_n(T)q-e_0\|_p\leq \|B_n(T)q-e_0\|_{p_n}<1/n.
$$
Let $W=\overline{R(q)}^{l_p}$ for short. Then $-q/2\in W$. For each $v\in W$, there are Laurent polynomials $P_n$ with positive integer coefficients such that $P_n(T)q\to v$. Since $W$ is closed with respect to addition and invariant under $T$ and $T^{-1}$, each $P_n(T)(-q/2)$ belongs to $W$, and so does its limit $-v/2$. Repeating this argument, we see that $(-1)^nv/2^n\in W$ for every $n\in\N$. Clearly, sums of these elements approximate any multiple of $v$. Thus, $W$ is a subspace of $l_p$. Then $B_n(T)q\in W$ as well, and therefore $e_0\in W$. Using that $W$ is invariant under $T$ and $T^{-1}$ again, we conclude that $W=l_p$. 

Also, $R(q)$ is dense in $c_0$, since any finitely supported sequence can be approximated by elements of $R(q)$ in $l_2$-norm (say), and thus in $c_0$ as well. This completes the proof of Theorem \ref{th1.2}.

\medskip 

It remains to prove Lemma \ref{lem4.1}. Fix an even, real-valued function $\chi\in C^{\infty}(\R)$ with $\chi(x)=1$ for $|x|\leq 1$ and $\chi(x)=0$ for $|x|\geq2$. For a finitely supported sequence $w\in l_1^0$, we let 
$$
\widecheck w(x)=\sum_{k}w_k e^{ikx}
$$
and, for $0<\d<\pi/2$, 
$$
F_{\d}(x)=\widecheck{w}(x)(1-\chi(x/\d)), \quad |x|\leq \pi.
$$
Since $\overline{F_{\d}(x)}=F_{\d}(-x)$ and $\sum_{k}\widehat{F_{\d}}(k)=F_{\d}(0)=0$, we see that $\widehat{F_{\d}}\in l_1^0$.

We will show that

(i) $\|\widehat{F_{\d}}-w\|_1\to0$ as $\d\to0$;

(ii) For each $\d\in(0,\pi/2)$ there are Laurent polynomials $A_n$ with positive integer coefficients such that
\begin{equation}\label{4.3}
\|A_n(T)\widehat{F_{\d}}+\widehat{F_{\d}}/2\|_p\to0 	
\end{equation}
as $n\to\infty$ for each $p>1$.

Clearly, these two claims imply Lemma \ref{lem4.1}.

\smallskip 

For (i), let $H_{\d}=F_{\d}-\widecheck{w}$ for short. Note that $\widecheck{w}(x)=O(\d)$ for $|x|\leq 2\d$, since $\widecheck{w}(0)=0$. Therefore,
$$
\|H_{\d}\|_1=\int_{-2\d}^{2\d}|\widecheck{w}(x)\chi(x/\d)|dx \ll \d^2
$$
and
\begin{align}
\|H_{\d}''\|_1=\int_{-2\d}^{2\d}\left|\widecheck{w}''(x)\chi(x/\d)+2\d^{-1}\widecheck{w}'(x)\chi'(x/\d)+\d^{-2}\widecheck{w}(x)\chi''(x/\d)\right|dx\ll 1	
\end{align}	
(here and in what follows we write $f\ll g$ when $|f|/g$ is bounded). Integrating by parts twice, we get
$$
|\widehat{H}_{\d}(k)| \ll \min\{\d^2,|k|^{-2}\}, \quad k\neq0,
$$
and also $|\widehat{H}_{\d}(0)|\ll \d^2$. This gives
$$
\|\widehat{F}_{\d}-w\|_1=\|\widehat{H}_{\d}\|_1 \ll \d, 
$$	
and (i) follows.

Now we turn to (ii). Fix $\d$. By Theorem \ref{th1.1}, there is a polynomial $P$ with positive integer coefficients such that $P(0)>0$ and $\max_{\d\leq x\leq 2\pi-\d}|P(e^{ix})|\leq 1/2$. Define
$$
D(z)=2P(z)P(z^{-1})-1, \quad A_n(z)=\frac{D(z)^n-1}{2}.
$$
Then, for each $n$, the Laurent polynomial $A_n$ has positive integer coefficients. We set 
$$
g(x)=D(e^{ix})=2|P(e^{ix})|^2-1, \quad f_n(x)=F_{\d}(x)g(x)^n.
$$
Then $-1\leq g(x)\leq -1/2$ for $\d\leq x\leq 2\pi-\d$, with $g(x)=-1$ only for finitely many points $x\in \T$. Since $F_{\d}(x)=0$ for $-\d\leq x\leq \d$, we see that 
\begin{equation}\label{4.5} 
\|f_n\|_1\to 0, \quad n\to\infty.
\end{equation}
Now we divide the arc $\d\leq x\leq 2\pi-\d$ into $N$ intervals where $g$ is monotone. On each such interval $I$ we have
$$
\int_{I}|(g(x)^n)'|dx =\int_{g(I)}n|t|^{n-1}dt \leq 2 
$$
and thus
$$
\|f_n'\|_1 \leq \|F_{\d}'\|_1+2N\|F_{\d}\|_{\infty} \ll_{\d} 1.
$$
Integrating by parts, we get $\widehat{f_n}(k)\ll 1/(1+|k|)$ for all $n\geq 1, k\in\Z$. Also $\widehat{f_n}(k)\to0$ for each $k$ as $n\to\infty$ by (\ref{4.5}). Since $\sum_{k}(1+|k|)^{-p}<\infty$ for $p>1$, we obtain $\|\widehat{f_n}\|_p\to0$ as $n\to\infty$ for each $p>1$. Finally, 
$$
\|A_n(T)\widehat{F_{\d}}+\widehat{F_{\d}}/2\|_p=\|D(T)^n\widehat{F_{\d}}\|_p/2=\|\widehat{f_n}\|_p/2
$$
and (ii) follows. This completes the proof of Lemma \ref{lem4.1}.

 \subsection{Proof of Theorem \ref{th1.3}}
Theorem \ref{th1.3} can be deduced from Theorem \ref{th1.2}. Let $u=(u_n)_{n\in\Z}$ be the sequence from Theorem \ref{th1.2} and $g$ be the indicator function of the interval $[0,1]$. 
%Define the operator $\mathcal{U}\colon l_p\to L_p(\R)$?
We claim that the function
$$
f(x)=\sum_{n\in\Z}u_ng(x-n)
$$
satisfies the property from Theorem \ref{th1.3}. Note that $\|f\|_p=\|u\|_p<\infty$ for $1\leq p<\infty$. Fix $p>1$ and let
$$
W=\overline{\Big\{\sum_{i=1}^kf(x-a_i): k\in\N, a_i\in\R\Big\}}^{L_p(\R)}
$$
for short. For any $(b_n)_{n\in\Z}\in l_p$ the function
\begin{equation}\label{3.6}
	\sum_{n\in\Z}b_ng(x-n)	
\end{equation}
can be approximated by sums of integer shifts of $f$, since $f(x-a)=\sum_{n\in\Z}u_{n-a}g(x-n)$ for $a\in\Z$. In particular, $\lambda f\in W$ for every $\lambda\in\R$ (take $b_n=\lambda u_n$). Taking sums of shifts of $\lambda f$ and passing to the limit gives $\lambda h\in W$ for every $h\in W$. Thus, $W$ is a linear subspace of $L_p(\R)$ which contains all functions of the form (\ref{3.6}) with $(b_n)\in l_p$. Therefore, $W$ contains the functions $g(x-a)$ for $a\in\R$. It follows that if $v\in L_{p'}(\R)$ (here $p'=p/(p-1)$) is such that  
$$
\int_{\R}h(x)v(x)dx=0
$$
for every $h\in W$, then $\int_{t}^{t+1}v(x)dx=0$ for every $t\in\R$. Thus, the function $\int_0^tv(x)dx$ is $1$-periodic and $v(x)=v(x+1)$ for almost all $x\in\R$. But this is possible only if $v=0$. Then $W=L_p(
\R)$ and the claim follows.

\end{document}